\documentclass{amsart}
\usepackage[T1]{fontenc}
\usepackage{lmodern,amssymb,booktabs,microtype}
\usepackage{graphicx}
\DeclareMicrotypeSet[expansion]{textfonts}{encoding=T1,family=rm*}
\UseMicrotypeSet[expansion]{textfonts}
\usepackage{xcolor}
\usepackage[hidelinks]{hyperref}

\definecolor{emailblue}{HTML}{0645AD}
\hypersetup{
pdftitle={Volume maxima and irrational dihedral angles for ideal polyhedra with eight to twelve vertices},
  pdfauthor={Nikolay Abrosimov and Vitaliy Ogarko}
}

\newtheorem{thm}{Theorem}
\newtheorem{lem}[thm]{Lemma}
\newtheorem{cor}[thm]{Corollary}

\newcommand{\HH}{\mathbb H}
\newcommand{\dd}{\,\mathrm d}
\newcommand{\arx}[1]{\href{https://arxiv.org/abs/#1}{\mbox{arXiv:#1}}}
\newcommand{\doi}[1]{doi: \href{https://doi.org/#1}{\mbox{#1}}}
\allowdisplaybreaks
\begin{document}

\title[Volume maxima for eight to twelve ideal vertices]{Volume maxima and irrational\\
dihedral angles for ideal polyhedra\\
with eight to twelve vertices}

\author[N. Abrosimov]{Nikolay Abrosimov}
\address[Nikolay Abrosimov]{Sobolev Institute of Mathematics,
630090, Russia, Novosibirsk, Koptyug ave.\ 4}
\email{\href{mailto:abrosimov@math.nsc.ru}{\textcolor{emailblue}{abrosimov@math.nsc.ru}}}

\author[V. Ogarko]{Vitaliy Ogarko}
\address[Vitaliy Ogarko]{School of Earth and Oceans, The University of Western
Australia, 35 Stirling Highway, Perth WA 6009, Australia}
\email{\href{mailto:vitaliy.ogarko@uwa.edu.au}{\textcolor{emailblue}{vitaliy.ogarko@uwa.edu.au}}}
\date{15 December 2026}

\begin{abstract}
For each $8\le n\le12$ we determine, up to isometry, the ideal
polyhedron of greatest volume among all convex ideal polyhedra
with $n$ vertices in hyperbolic three-space. The five combinatorial
types are, in order, the snub disphenoid, the triaugmented triangular
prism, the gyroelongated square bipyramid, the edge-contracted
icosahedron and the icosahedron. The maxima and equality cases are
unchanged for absolute algebraic volume on oriented triangulated
spheres with $n$ labels, allowing folds, self-intersections and
coincident vertices.
For $n=8$ and $n=11$ every dihedral angle is an irrational multiple
of $\pi$. In the eleven-vertex case we prove this for all twenty-seven
edges by reduction modulo $173$ in a coordinate field of degree
fourteen. Counterexamples to Rivin's Rational Angle Conjecture already
follow from Guo's results. We show that a triangulated counterexample
has at least eight vertices, even if flat diagonals are allowed.
We also prove the Volume max conjecture of
Doyle and Ellison for all prime $6$-nets with at most ten vertices.
\end{abstract}

\maketitle

\section{Introduction}
Let $P$ be the convex hull of $n$ distinct points on the sphere at
infinity of $\HH^3$. We wish to maximize the volume of $P$ without
prescribing its combinatorial type. For $8\le n\le12$ the maximum is
attained by a unique polyhedron up to isometry. In fact, for each of
these values of $n$ the same extremal problem can be solved in a
larger class. We allow an arbitrary triangulation of the sphere on
$n$ labels, map its vertices to the sphere at infinity and measure
the algebraic volume of the resulting oriented surface. Equality in
the volume bound forces this surface to be the boundary of the
maximizing convex polyhedron.

\subsection*{Dihedral angles at a maximum}
For a fixed realizable triangulation, Rivin's Rational Angle
Conjecture \cite[Conjecture~1]{R25} asserts that the dihedral angles
at a volume maximum are rational multiples of $\pi$. In the
eight-vertex case Table~1 of \cite{R25} gives the volume $6.488469$
and the denominator $11$. The volume agrees with ours to the stated
precision. By Theorem~\ref{eightthm} all eighteen angles are
incommensurable with $\pi$.\footnote{On a closed triangulated sphere the two
angle-sum conditions in \cite[Theorem~1, p.~3]{R25}, as printed,
give $(2n-4)\pi$ and $2n\pi$ for the same sum. In the planar disk
obtained by deleting the open star of a vertex, the angle sum
$2\pi$ for an embedding is imposed only at interior vertices.
We do not know which conditions were used in the computations
of \cite{R25}.}

Two counterexamples can already be deduced from Guo
\cite[Tables~1--2, Theorem~7.2]{G} and the correction \cite{corr}.
Consider first the triaugmented triangular prism $J_{51}$, which
has fourteen triangular faces. At the volume maximum for this type,
Guo's construction gives the angle $\pi/2+\arccos(3/4)$ along each
longitudinal edge of the prism. If this angle were a rational
multiple of $\pi$, then $3/2$ would be an algebraic integer.
For the second example, cap the two square faces of a square
antiprism to obtain the gyroelongated square bipyramid $J_{17}$.
The lateral edges of the antiprism retain their angle $\pi-\alpha_4$,
where $2\cos\alpha_4=\sqrt2-1$. The conjugate $-\sqrt2-1$ of $\sqrt2-1$ lies
outside $[-2,2]$, which is impossible for a sum of a root of unity
and its inverse. Neither argument requires a comparison between
different combinatorial types.

\subsection*{Algebraic volume}
Doyle and Ellison \cite[\S4]{DE} ask whether the convex equilateral
ideal realization of a prime $6$-net maximizes algebraic volume
among all realizations of that net. The eight-vertex polyhedron
of Theorem~\ref{eightthm} occurs in Doyle's atlas \cite{Atlas} as
\texttt{v8CCCACACACAAE}. Its face lattice is that of the snub
disphenoid $J_{84}$. Here and below a Johnson solid designates a
combinatorial type. Guo \cite[\S3]{G} lists $J_{84}$, but
\cite[Theorem~7.2]{G} stops at $J_{83}$ and Examples~8.1--8.5
of that paper do not include $J_{84}$.

For nine and ten vertices the maximizers are Guo's realizations of
$J_{51}$ and $J_{17}$, respectively. For eleven vertices we obtain a
realization of the graph formed by contracting an edge of the
icosahedron. As in the eight-vertex case, all the dihedral angles
are incommensurable with $\pi$. For twelve vertices Rivin's
Corollary~1 to Theorem~14.3 \cite[p.~576]{R94} gives the maximality
of the regular ideal icosahedron within its combinatorial type.
In each case our comparison includes all triangulations on the
given number of labels and all their oriented realizations.

\subsection*{Conventions and statements of the results}
We normalize the curvature of $\HH^3$ to be $-1$. By an
\emph{ideal cycle} we mean an oriented simplicial triangulation of
$S^2$ together with an assignment of points of $\partial\HH^3$ to
its vertices. We straighten the faces and cone them from a common
point. The sum $V$ of the signed volumes of the resulting tetrahedra
is independent of the cone point (Section~\ref{sec:cone}).
A tetrahedron with repeated vertices contributes zero.
We orient a convex boundary so that $V>0$. All dihedral angles
are interior angles. We use the notation
\[
 \Lambda(t)=-\int_0^t\log|2\sin s|\dd s,\qquad
 v_3=3\Lambda(\pi/3),\qquad G=2\Lambda(\pi/4).
\]
Thus $v_3$ is the volume of the regular ideal tetrahedron and $G$
is Catalan's constant. In the following five theorems uniqueness
is understood up to isometry, relabelling and reversal of orientation.

\begin{thm}\label{eightthm}
Put
\[
 u=\frac{\sqrt{13}-3}{2},\qquad h=\sqrt{2+u},\qquad
 a=\frac{3}{2h},\qquad \theta=\arccos(u/2).
\]
Among ideal cycles on eight labels, $|V|$ attains its maximum
precisely on the boundary of the convex hull of $\infty$ and the
seven complex numbers
\[
 O=0,\quad T=i,\quad D=-(1+u)i,\quad
 S_\pm=\pm a-iu/2,\quad P_\pm=\pm uh/2-i/2.
\]
All faces are triangular. The dihedral angles $\theta$,
$\pi-\theta$ and $(\pi+\theta)/2$ occur with multiplicities
six, eight and four, respectively. None is a rational multiple
of $\pi$.
\end{thm}

\begin{thm}\label{ninethm}
The unique maximizer of $|V|$ on nine labels is the boundary of
the convex ideal polyhedron of type $J_{51}$ obtained by attaching
a regular ideal square pyramid to each lateral face of an ideal
triangular prism. Its volume exceeds $8v_3$. The dihedral angle
at each of the three longitudinal edges is $\pi/2+\arccos(3/4)$,
an irrational multiple of $\pi$.
\end{thm}

\begin{thm}\label{tenth}
The boundary of Guo's convex ideal gyroelongated square bipyramid
$J_{17}$ uniquely maximizes $|V|$ on ten labels. Its volume exceeds
$9.8$. For every other triangulation on ten labels, $|V|<9.8$.
\end{thm}

\begin{thm}\label{thm:eleven}
The unique maximizer of $|V|$ on eleven labels is the boundary of
the strictly convex ideal realization of the edge-contracted
icosahedral graph constructed in Section~\ref{sec:ext}.
Its volume $V_{11}$ satisfies
\[
 11.4492897426 < V_{11} < 11.4492897983 .
\]
All twenty-seven interior dihedral angles are irrational multiples
of $\pi$.
\end{thm}

\begin{thm}\label{thm:twelve}
The boundary of the regular ideal icosahedron uniquely maximizes
$|V|$ on twelve labels. Its volume is
\[
 V_{12}=5\Lambda(2\pi/5)+25\Lambda(\pi/5)
       \simeq13.5296281985 .
\]
\end{thm}

Triangulating the polygonal facets of a convex ideal polyhedron
preserves its volume. Since the five maximizing boundaries have
no flat diagonals, the theorems give uniqueness also among convex
ideal polyhedra with the prescribed number of vertices.

\subsection*{Comparison with the Euclidean problem}
The same five graphs occur in the corresponding problem for
Euclidean volume and vertices on the unit sphere. The eight-vertex
case is due to Berman and Hanes \cite[pp.~82--84]{BH}. For nine
vertices, Hoehner and Ledford \cite[Theorem~1.1 and Lemma~3.1]{HL9}
completed the argument begun by Wimmer \cite{Wimmer}. Hoehner
\cite[Theorems~1.1--1.2]{H10} determined the maximizer for ten
vertices and its combinatorial type for eleven. In the ideal
case we also determine the eleven-vertex realization up to isometry.
For the classical case of twelve vertices we refer to
\cite[\S1.1]{HL9} and the references therein.

Both problems involve a compatibility condition along shared edges.
In the Euclidean problem, angles prescribed independently on two
faces may give different lengths to their common edge. Hoehner discusses this obstruction for fourteen
vertices in \cite[Remark~6.1]{H10}. Compare also the supporting
planes for Euclidean cone volumes in
\cite[Lemma~3.19 and Remark~3.20]{H10}.

In the ideal case, sending a vertex to infinity reduces the volume
calculation to a sum over the triangles of a disk. The volume of
each positively oriented tetrahedron is a strictly concave function
of its angles \cite[Theorem~2.1 and Proposition~6.3]{R94}.
At a realization with tangent horospheres, the coefficients in
the supporting planes can be normalized to agree at each interior
vertex. Under the diameter condition of Lemma~\ref{support} their
sign allows an angle sum of any positive multiple of $2\pi$.
Thus the bound applies even when the disk overlaps itself, and
one need not impose length compatibility on the competing triples.
A separate estimate is needed when a tetrahedron has nonpositive
volume.

The comparison for eleven and twelve vertices occupies
Section~\ref{sec:ext}. In Section~\ref{sec:arith} we use reduction
modulo $173$ to prove the angle assertion of
Theorem~\ref{thm:eleven}. Corollary~\ref{prime} concerns each prime
$6$-net on at most ten vertices. Finally, Theorem~\ref{smallthm}
shows that eight is the least number of vertices of a triangulated
counterexample to Rivin's conjecture.

\section{The eight-vertex realization}
Let $I=\infty$ and let $P_*$ be the convex hull of the points in
Theorem~\ref{eightthm}. Write $V_*$ for its volume.

\begin{figure}[ht]
\centering
\begin{minipage}{.40\linewidth}
\includegraphics[width=\linewidth]{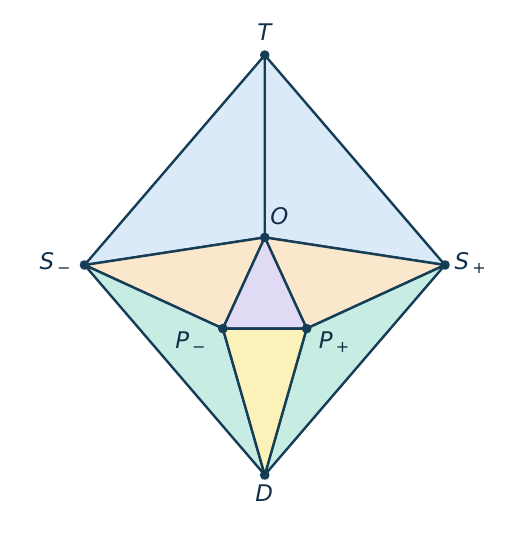}
\end{minipage}\hfill
\begin{minipage}{.58\linewidth}
\small
\begin{tabular}{@{}lcl@{}}
\toprule
Triangle & Count & Squared side lengths\\
\midrule
$OTS_\pm$ &2& $1,1,h^2$\\
$OS_\pm P_\pm$ &2& $1,u,uh^2$\\
$DS_\pm P_\pm$ &2& $h^2,uh^2,uh^2$\\
$OP_+P_-$ &1& $u,u,u^2h^2$\\
$DP_+P_-$ &1& $uh^2,uh^2,u^2h^2$\\
\bottomrule
\end{tabular}
\end{minipage}
\caption{The link of the vertex at infinity. Coning the eight triangles
to infinity decomposes the hull into tetrahedra. Signs in each row
are taken alike.}
\label{linkfig}
\end{figure}

\textit{The triangulation.}
Since $u^2+3u=1$ and $a^2=1-u^2/4$, the quadrilateral
$TS_+DS_-$ is a rhombus of side $h$. To obtain the triangulation
in Figure~\ref{linkfig}, join the interior point $O$ to the four
vertices. Each point $P_\pm$ lies in the interior of the corresponding
triangle $OS_\pm D$. Indeed, its barycentric coordinates at $S_\pm,D$
are $uh/(2a)$ and $(1-u^2h/(2a))/(2(1+u))$, respectively. Both are
positive and their sum is less than one since $.30<u<.31$.
After subdividing the two triangles at these points, we can replace
$OD$ by $P_+P_-$, since the two segments meet in their interiors.

The squared lengths in the table follow from the coordinates.
The triangles in the second row are right-angled at $P_\pm$ since
$u+uh^2=1$, and those in the last two rows are acute. In the first
and third rows only the angle opposite a side of the rhombus can be
obtuse. The two right angles lie opposite distinct edges, each shared
with a triangle in the first row. Hence the angles opposite any
interior edge have sum strictly less than $\pi$.

This is the strict local Delaunay condition. Indeed, by the circle
criterion the piecewise affine interpolant of $|z|^2$ is convex
across each interior edge, with distinct slopes on the two sides.
Restricting to line segments proves convexity on the rhombus.
Thus the closed circumdisk of each triangle contains no vertices
other than its own. The corresponding hemispheres support the ideal
hull. The four vertical planes over the sides of the rhombus give
the faces incident to infinity.

\textit{Angles and arithmetic.}
The scalar product of the two unit vectors along the sides issuing
from $T$ gives the link angle $\theta$. The angle at $D$ is also
$\theta$, and the angles at $S_\pm$ are $\pi-\theta$.
The angles of the triangles, in the order of the vertices in each
row, are
\[
\begin{array}{c|ccc}
OTS & \pi-\theta&\theta/2&\theta/2\\
OSP &(5\theta-\pi)/4&(3\pi-5\theta)/4&\pi/2\\
DSP &(\pi-\theta)/4&(\pi-\theta)/4&(\pi+\theta)/2\\
OP_+P_- &(\pi-\theta)/2&(\pi+\theta)/4&(\pi+\theta)/4\\
DP_+P_- &(3\theta-\pi)/2&3(\pi-\theta)/4&3(\pi-\theta)/4 .
\end{array}
\]
For example, the cosine of the angle at $P$ in $DSP$ is
$1-1/(2u)=-(1+u)/2=-\sin(\theta/2)$. Symmetry at $T$ gives the
first row, and the angle sums at $S,D,O$ determine the remaining
entries. The interior dihedral angle at each finite edge is the sum
of the planar angles opposite it, with just one summand for a side
of the rhombus. Counting these angles gives the multiplicities in
Theorem~\ref{eightthm}.

If $\theta/\pi$ were rational, we would have
$u=\zeta+\zeta^{-1}$ for a root of unity $\zeta$. All conjugates of
$u$ would then lie in $[-2,2]$. But the other root of its minimal
polynomial $X^2+3X-1$ is $(-3-\sqrt{13})/2<-2$. Neither of the
other two angles can be a rational multiple of $\pi$, since either
would imply that $\theta/\pi$ is rational.

For comparison with the tolerance $10^{-10}$ in \cite[\S3.3]{R25},
each of the three ratios differs from every $p/q$ with $1\le q\le100$
by more than $6\cdot10^{-6}$. The ancillary program uses alternating
series to bound $\theta/\pi$ between $0.451625770800826063$ and
$0.451625770800826065$, then checks the three intervals by rational
arithmetic.

\textit{The decoration.}
Take the horosphere centred at infinity to be the plane of height
$h$. At the finite vertices take horospheres of diameters
\[
 d_T=d_D=d_{S_\pm}=h,\qquad d_O=1/h,\qquad d_{P_\pm}=uh .
\]
By Figure~\ref{linkfig}, $|z_i-z_j|^2=d_i d_j$ on every finite
edge. Thus the horospheres at the endpoints of each edge are tangent.
Rescaling the plane by $1/h$ gives the vertex function
$\sqrt{d_i/h}$ of \cite[\S6]{DE}, equal to one on the boundary.
Once we have proved in Section~4 that the graph is prime,
\cite[Proposition~3]{DE} identifies this hull as its convex
equilateral realization. Summing the values of the Lobachevsky
function at the angles in the table gives $V_*\simeq6.4884689842$.

\textit{A Euclidean angle question.}
The Luxembourg Experimental Mathematics Lab \cite{LuxEML} asks
whether every black-face angle in a maxvol-structure is a multiple
of $2\pi/m$, where $m$ is the least common multiple of the black-face
degrees. Even the octahedral graph with alternating face colours
and unit equilateral triangles violates this condition, since $m=3$
and each angle is $\pi/3$.

The decoration of $P_*$ gives an example in which all black angles
are irrational multiples of $\pi$. In the medial graph of $P_*$
take the white faces to be unit equilateral triangles and the black
faces to be the Euclidean links of the ideal vertices. To see that
the side lengths agree, send an ideal vertex to infinity with its
horosphere at height $H$. The neighbouring horospheres all have
diameter $H$. Consecutive ones are tangent, so their base points
are at distance $H$. Rescaling the link to side length one gives
a convex polygon whose angles are the dihedral angles along the
incident edges. Opposite black angles at a medial vertex correspond
to the same edge and hence agree, as do the opposite white angles.
In this example $m=20$.

\section{A bound for oriented competitors}\label{sec:cone}
For the use of algebraic hyperbolic volume in the theory of
fillings, see Sleator, Tarjan and Thurston \cite[\S3.2, Lemma~7]{STT} and
Doyle, Ellison and Wang \cite{DEW,DEWT}. We shall choose the cone
point so as to bound the absolute algebraic volume of an ideal cycle.

We recall why the volume is independent of the cone point.
The signed tetrahedral volume satisfies the five-point identity.
For five finite points, apply Stokes' theorem to the pullback of
the volume form of $\HH^3$ under the affine map of the standard
four-simplex to the Klein ball. For distinct ideal points, take
radial limits. Indeed, if $z_i$ are the vertices of an approximating
tetrahedron and $\lambda_i$ are barycentric coordinates, then
\[
 1-\left|\sum_i\lambda_i z_i\right|^2
 =\sum_i\lambda_i(1-|z_i|^2)+
 \sum_{i<j}\lambda_i\lambda_j|z_i-z_j|^2
 \ge c(1-\max_i\lambda_i).
\]
For the inequality, retain only pairs containing a fixed maximal
coordinate and use uniform separation of the vertices. This
coordinate is at least $1/4$. Since the affine Jacobians are bounded,
the volume density in simplex coordinates is at most
$C(1-\max_i\lambda_i)^{-2}$. A barycentric neighbourhood of radius
$s$ about a corner has volume $O(s^3)$. Thus dominated convergence
applies even when the limiting vertices are coplanar. If two points
coincide, the identity follows by alternation. Applying it to each
face and the two cone points, we find that the terms indexed by
edges cancel in pairs.

Cone from a vertex $v$ of degree $d$. The $m=2n-4-d$ triangles
outside its open star form a disk $K$ bounded by the link of $v$.
Send $v$ to infinity and orient the plane so that positive
tetrahedra correspond to counterclockwise triangles. A positive
tetrahedron has volume
\[
 g(A,B,C)=\Lambda(A)+\Lambda(B)+\Lambda(C)
\]
where $A,B,C$ are the Euclidean angles of its triangle \cite[Theorem~7.2.1, p.~160]{M}.
On the open simplex $A+B+C=\pi$ the Hessian in $A,B$ has first
diagonal entry $-\cot A-\cot C<0$ and determinant one. Thus $g$ is
strictly concave and attains its maximum $v_3$ at equal angles.

\begin{lem}\label{support}
Suppose that a convex ideal reference realization admits horospheres
tangent along every edge and that all $m$ tetrahedra obtained by
coning from $v$ are positive. Let $H$ be the height of the horosphere
at infinity and $d_i$ the diameters at the finite vertices. Suppose
$d_i\le H$ at every interior vertex of $K$. Assign to each triangle
of $K$ three positive angles of sum $\pi$. If the sum at each
interior vertex satisfies $A_i^{\rm tot}\ge2\pi$, then
\[
 \sum_K g\ \le\ V_{\rm ref}.
\]
Equality holds only when all labelled angles agree with those of
the reference realization. If $V_{\rm ref}>(m-1)v_3$, this
realization uniquely maximizes absolute algebraic volume among
cycles of its type, up to isometry and orientation.
\end{lem}
\begin{proof}
At a reference triangle of circumradius $R$, the sine rule and
$|z_j-z_k|^2=d_jd_k$ give
\[
 -\log(2\sin A_i)=\log R-\tfrac12(\log d_j+\log d_k).
\]
In the supporting-plane inequality for $g$, adding a common constant
to the three coefficients of a triangle has no effect, since the
angle sum is fixed. The right-hand side differs from
$\tfrac12\log d_i$ by such a constant. Subtracting a further
$\tfrac12\log H$ at each corner and summing, we obtain
\[
 \sum_K g - V_{\rm ref}\ \le\
 \tfrac12\sum_{i\ {\rm interior}}\log(d_i/H)(A_i^{\rm tot}-2\pi)
 \ \le\ 0,
\]
since the boundary diameters are $H$ and the reference triangles
tile a polygon. To see the latter, follow vertical lines over the
interior of the projected hull upwards to its lower faces.
Positivity excludes vertical triangles in $K$. Strict concavity
gives the equality assertion. The assigned triples need satisfy
no compatibility conditions along the edges.

Now orient the competing cycle so that $V\ge0$. If any of the $m$
summands is nonpositive, then $V\le(m-1)v_3$. Otherwise every
triangle of the disk is finite and positively oriented. For an
interior vertex $i$, list its neighbours $j_1,\ldots,j_q$ in cyclic
order, with $j_{q+1}=j_1$, so that the faces $(i,j_k,j_{k+1})$
are positive. Then
\[
 \arg\frac{z_{j_{k+1}}-z_i}{z_{j_k}-z_i}\in(0,\pi),\qquad
 \prod_{k=1}^q\frac{z_{j_{k+1}}-z_i}{z_{j_k}-z_i}=1 .
\]
Thus the incident angles sum to a positive multiple of $2\pi$ even
if the triangles overlap, and the first assertion applies.
In case of equality, use a similarity to match one directed edge
with its reference edge. The angles and the orientation then
determine the third vertex of any incident triangle. Since the
dual graph of the disk is connected, this determines the whole
realization.
\end{proof}

The diameter condition follows from a maximum principle when the
interior degrees are at most six. Suppose the largest diameter is
$d_i>H$. In each incident triangle put $x=\sqrt{d_j/d_i}$,
$y=\sqrt{d_k/d_i}$. Then $2\cos A_i=x/y+y/x-xy\ge1$, with
equality only for $x=y=1$. Since the angles at $i$ sum to $2\pi$,
the degree is six and every neighbour has the same diameter.
Repeating the argument along a path to the boundary contradicts
$d_i>H$.

It follows that if a cycle has greater absolute volume than the
strictly convex equilateral ideal realization of its $6$-net, then,
on orienting the cycle to have positive volume, \emph{every} choice
of apex yields a nonpositive summand. This conclusion requires no
lower bound on the reference volume.

\section{The eight-vertex maximum}
\begin{proof}[Proof of Theorem~\ref{eightthm}]
To cone from $O$, apply $z\mapsto1/z$. The horosphere at infinity
now has height $H=1/d_O=h$. The diameter at $I$ becomes $1/h$,
and the other finite diameters become $d_i/|z_i|^2$. In particular
the diameter at $D$ is $h/(1+u)^2$. The disk $K$ has boundary
$TS_+P_+P_-S_-$ and just two interior vertices $I,D$, both with
diameters less than $H$. To bound the volume from below, assign
the following angles to the seven triangles.
\begin{center}
\begin{tabular}{@{}lcc@{}}
\toprule
Triangles & Right angle at & Other two angles\\
\midrule
$ITS_\pm,\ IDS_\pm$ & $I$ & $\pi/4,\pi/4$\\
$DS_\pm P_\pm,\ DP_+P_-$ & $D$ & $\pi/4,\pi/4$\\
\bottomrule
\end{tabular}
\end{center}
The angle sums are $4(\pi/2)$ at $I$ and $2(\pi/4)+3(\pi/2)$ at $D$.
Since $\Lambda(\pi/2)=0$, each triangle contributes $G$, and
Lemma~\ref{support} gives $V_*\ge7G$. The alternating series
estimates for $\Lambda(t)=\sum_{j\ge1}\sin(2jt)/(2j^2)$ give
\[
 G>1-\tfrac19+\tfrac1{25}-\tfrac1{49}>0.90,\qquad
 v_3<\tfrac{3\sqrt3}{4}
 \left(1-\tfrac14+\tfrac1{16}-\tfrac1{25}+\tfrac1{49}\right)<1.04.
\]
Thus $V_*\ge7G>6v_3$. The second assertion of Lemma~\ref{support},
with $m=7$, proves uniqueness for this combinatorial type.

It remains to compare the triangulations. Let $\Delta$ be the
maximum degree. Coning from a vertex of this degree gives
$|V|\le(2n-4-\Delta)v_3$. For eight vertices the sum of the degrees
is $36$, so $\Delta\ge5$. If $\Delta\ge6$, the upper bound is at
most $6v_3$. If a vertex has degree three, replace its star by the
triangle on its neighbours. The resulting seven-vertex sphere has
maximum degree at least five by Euler's formula. Since the two cycles
differ by a tetrahedral boundary, the original absolute volume is at
most $5v_3+v_3$, even if the vertices are not in general position.

The only remaining degree sequence is $4^4 5^4$. A separating
triangle would have one or two interior vertices on its smaller
side. A single such vertex would have degree three. With two,
the disk has nine edges, three on the boundary and at most one
joining the two interior vertices. Their degree sum is therefore
at most seven, also impossible.

The link of a vertex of degree five is consequently a chordless
pentagon, since a chord would give a separating triangle through
the vertex. The complementary disk has two interior vertices and
seven triangles. In the absence of chords, the five boundary edges
belong to five distinct triangles. Each of the two remaining
triangles contains both interior vertices. Label each boundary edge
by the third vertex of its triangle. By the links of the boundary
vertices, the label changes precisely at the third vertices of the
two triangles on the edge joining the interior vertices. The boundary
thus consists of two arcs, each with a constant label. An arc of
length $l$ gives its interior vertex degree $l+2$. The lengths are two
and three, which determines the graph up to isomorphism. This is
the graph of the disk above, completed by the star of the apex,
namely the prime graph $J_{84}$ of \cite{Atlas}.

Triangulating the polygonal faces of a convex competitor preserves
its volume. Equality forces the strictly simplicial realization
already obtained and hence precludes any flat diagonal.
\end{proof}

\section{The nine-vertex maximum}
\begin{proof}[Proof of Theorem~\ref{ninethm}]
Denote corresponding vertices of the two triangular faces of the
prism by $T_0,T_1,T_2$ and $B_0,B_1,B_2$. Let $C_i$ be the apex
of the pyramid on the square omitting $T_i,B_i$.
Guo \cite[Tables 1--2 and Theorems 7.1--7.2]{G} constructs a strictly
convex ideal realization with horospheres tangent along all edges
and proves its maximality among convex polyhedra of this type.
In coordinates, put $\omega=e^{2\pi i/3}$ and
$r=(\sqrt7+\sqrt3)/2$, and take
\[
 T_i=r\omega^i,\qquad B_i=r^{-1}\omega^i,\qquad C_i=-\omega^i.
\]
The corresponding horosphere diameters are
$\sqrt3\,r,\sqrt3/r,(\sqrt7-1)/\sqrt3$, respectively. Tangency
follows from $r-r^{-1}=\sqrt3$ and $r+r^{-1}=\sqrt7$.

Under inverse stereographic projection the two rims lie at heights
$\pm\sqrt{3/7}$ and have radius $2/\sqrt7$. The apices lie on the
equator. The horizontal projection of the hull is a hexagon with
alternating radii $2/\sqrt7,1$ at angular intervals of $\pi/3$.
It is strictly convex since each radius exceeds half the other.
The vertical planes through its sides support six triangles, each
containing a longitudinal edge. The plane
$-x+(1-1/\sqrt7)z/\sqrt{3/7}=1$ supports $C_0T_1T_2$, with the
other vertices strictly below it. Applying the symmetries of the
prism gives six such faces. Together with the two horizontal
faces these account for all fourteen triangles.

By Guo's tables the dihedral angle of a pyramid is $\pi/2$ at each
lateral edge and $\pi/4$ at each base edge. The prism contributes
$\alpha=\arccos(\sqrt2/4)$ along the six rim edges and
$\beta=\arccos(3/4)$ along the three longitudinal edges.
Adding the angles along the glued faces gives $\pi/2$ at twelve
edges, $\alpha+\pi/4$ at six and $\beta+\pi/2$ at three.
If $\beta/\pi$ were rational, $2\cos\beta=3/2$ would be an algebraic
integer. Likewise $2\cos\alpha=\sqrt2/2$ cannot be an algebraic
integer, since its square is rational and nonintegral. Hence both
angles along the glued faces are irrational multiples of $\pi$.

Either base diagonal divides a regular ideal square pyramid into
two tetrahedra of volume $G$. The volume of the hull is therefore
the prism volume plus $6G$, or approximately $8.16253835$, in
agreement with \cite[Table 1]{R25}.

\textit{A strict lower bound.}
Coning from $T_0$ leaves a disk with interior vertices $B_1,B_2,C_0$.
Assign angles to its triangles as in the table, in vertex order and
in units of $\pi/20$, where $i=1,2$ and $j=3-i$.
\begin{center}
\begin{tabular}{@{}lcc@{}}
\toprule
Triangle & Count & Angles\\
\midrule
$T_i B_i C_j,\ B_0 B_i C_j$ & 4 & $(5,10,5)$\\
$T_1 T_2 C_0$ & 1 & $(4,4,12)$\\
$T_i B_i C_0$ & 2 & $(4,6,10)$\\
$B_0 B_1 B_2$ & 1 & $(4,8,8)$\\
$B_1 B_2 C_0$ & 1 & $(6,6,8)$\\
\bottomrule
\end{tabular}
\end{center}
The angles at each interior vertex sum to $40$ units.
Put $L=\Lambda(\pi/5)$. By $\Lambda(\pi-t)=-\Lambda(t)$ and the
duplication identity $\Lambda(2t)=2\Lambda(t)-2\Lambda(\pi/2-t)$,
the sum of the nine volumes is
\[
 4G+5L+4\Lambda(3\pi/10)+2\Lambda(2\pi/5)=4G+9L .
\]
For the volume of the hull we obtain
$V_{51}\ge4G+9L>8v_3$. The first inequality follows from
Lemma~\ref{support}. For the second, put
$D_{p,r}(k)=(pk+r)^{-2}-(pk+p-r)^{-2}$ and group the terms of
the Fourier series by residue class. This gives
\begin{align*}
 G&>\sum_{k=0}^7D_{4,1}(k)>0.91547,\\
 L&>\tfrac12\sum_{k=0}^7\big(0.95105 D_{5,1}(k)+0.58778 D_{5,2}(k)\big)>0.49845,\\
 v_3&<\frac{3(1.73206)}4\left(\sum_{k=0}^7D_{3,1}(k)+\frac1{25^2}\right)<1.01628.
\end{align*}
The omitted blocks for $G,L$ are positive. In the series for $L$
we have replaced $\sqrt{10\pm2\sqrt5}/4$ by the indicated rational
lower bounds. For $v_3$ we have retained the next positive term.
Thus $4(0.91547)+9(0.49845)-8(1.01628)=0.01769$ is a positive
lower bound for the difference. Since $m=9$, Lemma~\ref{support}
also gives uniqueness among all cycles of this type.

\textit{The other triangulations.}
On nine vertices the degree sum $42$ gives $\Delta\ge5$.
If $\Delta\ge6$, coning gives the upper bound $8v_3$.
Removing a vertex of degree three changes the volume by at most
$v_3$ and leaves an eight-vertex sphere of absolute volume at most
$7v_3$. We may therefore assume that all degrees are four or five.
By Section~4 neither side of a separating triangle can contain just
one or two interior vertices. The only possible division is $3+3$.
Each disk then has twelve edges, including the three boundary edges.
At most three join interior vertices, so at least six join the
interior to the boundary on each side. The sum of the degrees of
the boundary vertices would be at least $6+6+6=18$, a contradiction.

The chordless link of a vertex of degree five bounds a pentagonal
disk with three interior vertices. Five distinct triangles meet
the boundary edges. Each of the other four triangles contains an
edge joining two interior vertices. Let $e$ count such edges and
$t$ count triangles with three interior vertices. Counting incidences
gives $2e=4+2t$. Thus the interior vertices induce a path or a triangle.

As in Section~4, label each boundary edge by the third vertex of
its triangle. A boundary vertex has at most two interior neighbours,
since it is already adjacent to the apex and its two neighbours on
the pentagon. Its link in the disk therefore traverses one edge of
the interior graph if the label changes there, and none otherwise.

If the interior graph is a path, each edge is traversed twice.
There are then four changes of label. Each leaf must label at least
two consecutive edges to have degree at least four. The middle vertex
labels two nonempty arcs separating the two leaf labels. This
requires at least six boundary edges, a contradiction.

If the interior graph is a triangle, each edge is traversed once.
An arc of length $l$ with constant label gives the corresponding
vertex degree $l+3$, so $l\le2$. The three lengths are $1,2,2$.
They determine a unique graph up to isomorphism, realized by the
capped prism $J_{51}$ above. Triangulating any polygonal facets
again proves the assertion for convex polyhedra.
\end{proof}

\section{The ten-vertex maximum}\label{ten}
For the maximizing graph on ten vertices, coning from a vertex
of maximum degree gives eleven tetrahedra. Even if one has
nonpositive volume, the bound from the other ten exceeds the volume
of the proposed maximizer. We shall use the angle sums at the
vertices of the disk to locate the exceptional triangle.

\subsection*{Volume bounds at an interior vertex}
Put $w(t)=\Lambda(t)+2\Lambda((\pi-t)/2)$ for $0\le t\le\pi$.
By concavity in the other two angles, the volume of a positive
tetrahedron with one angle $t$ is at most $w(t)$. We have
\[
 w'(t)=-\log(2\sin(t/2)),\quad w''(t)=-\tfrac12\cot(t/2),\quad
 w(t)=\sum_{k\ge1}\frac{\sin(kt)}{k^2}=2\Lambda(t/2).
\]
In particular $w(\pi/2)=G$ and $w(\pi/3)=v_3$. We shall also use
\[
 w(2\pi/3)=\tfrac23 v_3,\qquad
 w(\pi/6)=\tfrac23 G+\tfrac14v_3<0.866 .
\]
To prove the first identity, compare the series at $\pi/3$ and
$2\pi/3$. Only the even terms change sign, and their sum at $\pi/3$
is $w(2\pi/3)/4$. In the second identity the even terms contribute
$v_3/4$. For odd $k$ we have $\sin(k\pi/6)=\sin(k\pi/2)/2$ except
at multiples of three, where the factor is $-1$. The odd multiples
of three contribute $-G/9$ to the series for $G$, giving the formula.

The estimates in Section~5 give $1.014<v_3<1.01628$ and
$0.91547<G<0.917$. For the lower bound on $v_3$, omit the last
positive term in the upper sum and use $\sqrt3>1.73205$. For the
upper bound on $G$, add $1/33^2$ to the lower sum.

\begin{lem}\label{bad}
Suppose exactly one of the $m$ summands in a coning is nonpositive.
If an interior vertex of degree four lies outside the exceptional
triangle, then
\[
 V\le (m-5)v_3+4G .
\]
If the exceptional triangle contains two interior vertices, each
of degree four or five, then for the degree $d$ of at least one
of these vertices we have
\[
 V\le (m-d)v_3+(d-1)w(\pi/6)\quad(d=4),\qquad
 V\le(m-5)v_3+4G\quad(d=5).
\]
\end{lem}
\begin{proof}
At an interior vertex of degree four outside the exceptional
triangle, the four angles sum to at least $2\pi$. The first bound
follows by concavity of $w$ and its monotonic decrease beyond
$\pi/3$.

In the second case each edge of the exceptional triangle meets an
interior vertex. It thus belongs to a second triangle of the disk,
which is positive. Consequently all three vertices of the exceptional
triangle have distinct finite images. At one of the two interior
vertices the unsigned angle is $b\le\pi/2$, where a collinear
triangle is taken to have angles $0,0,\pi$.

At this vertex the exceptional turn is $-b$ modulo $2\pi$. The
product identity in the proof of Lemma~\ref{support} shows that the
other $d-1$ turns sum to $b+2k\pi$ for some integer $k\ge0$.
Their mean is at most $\pi/6$ if $k=0$ and at least $2\pi/(d-1)$
otherwise. For $d=4$ we have $w(2\pi/3)<w(\pi/6)$, and for $d=5$
we have $w(\pi/6)<G$. Applying Jensen's inequality to the positive
terms in the star and discarding the nonpositive term gives the
asserted bounds.
\end{proof}

\subsection*{The capped square antiprism}
Guo \cite[\S6.3, (4)]{G} expresses the volume of an ideal antiprism
as a function of the rim angle and derives the maximizing value
$\alpha_n=\arccos(\cos(\pi/n)-1/2)$. For a more general formula for
twisted ideal drums see Chesebro et al.\ \cite[Theorem~1]{Drums}.
We shall use the case $n=4$.

\begin{proof}[Proof of Theorem~\ref{tenth}]
Take the poles $U=\infty$, $D=0$ and the two square rims
\[
 T_j=r\,\mathrm i^j,\qquad B_j=r^{-1}e^{\pi\mathrm i/4}\mathrm i^j,
 \qquad r>1,\qquad r^2+r^{-2}=2+\sqrt2
 \quad (j\in\mathbb Z/4).
\]
These are coordinates for Guo's capped square antiprism $J_{17}$
\cite[Tables 1--2, \S7]{G}. Its faces are
\[
 UT_jT_{j+1},\quad DB_jB_{j+1},\quad T_jT_{j+1}B_j,\quad
 T_jB_{j-1}B_j .
\]
On the sphere the rims have equal Euclidean radii and opposite
heights. The relation $r^2+r^{-2}=2+\sqrt2$ makes the chord
length of a rim edge equal to that of an edge joining the two rims.
The two caps are the regular square pyramids of Guo's construction.

For the decoration take the horosphere at $U$ of height $\sqrt2\,r$
and the horospheres at $D,T_j,B_j$ of diameters
$1/(\sqrt2\,r),\sqrt2\,r,\sqrt2/r$, respectively. To verify tangency,
observe that the squared lengths of the edges joining the rims in
the plane are $2$. The dihedral angles are $\pi/2$ on the edges
incident to the poles, $\pi-\alpha_4$ between the rims and $\alpha_4+\pi/4$
on the rims, eight of each. As in Section~1,
$2\cos\alpha_4=\sqrt2-1$. The volume is approximately
$9.83931548$, in agreement with the ten-vertex entry of \cite[Table 1]{R25} to the precision
given there. The irrationality of the rim angle rules out the
proposed denominator $14$.

\begin{figure}[ht]
\centering
\includegraphics[width=.86\linewidth]{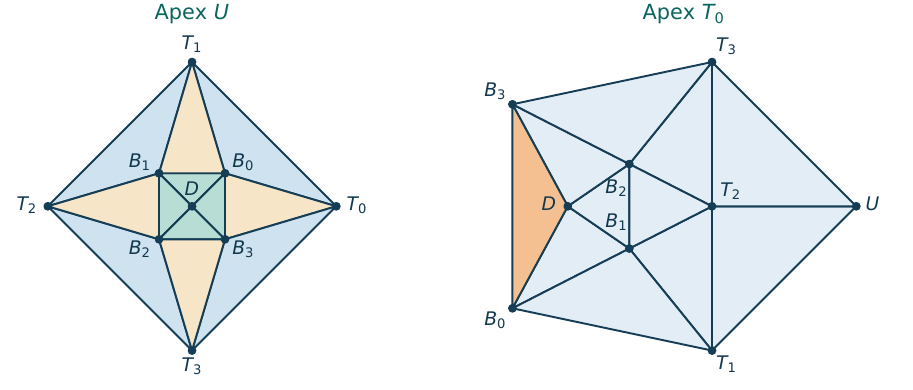}
\caption{Coning the convex realization of $J_{17}$ from two vertices.
The disk on the left gives the three classes of triangles in the
lower bound. In the disk on the right, only the orange triangle
$DB_3B_0$ can give a nonpositive summand when a competitor of
volume at least $9.8$ is coned from $T_0$.}
\label{tenfig}
\end{figure}

Cone from $U$ as in Figure~\ref{tenfig}. To the four triangles of
each kind assign the following angles, in vertex order and in
units of $\pi/12$.
\[
 DB_jB_{j+1}:(6,3,3),\qquad T_jT_{j+1}B_j:(2,2,8),\qquad
 T_jB_{j-1}B_j:(2,5,5).
\]
The angle sum at $D$ and at each $B_j$ is $24$ units. Hence by
Lemma~\ref{support} the volume of the capped antiprism satisfies
\[
 V_{17}\ge4G+4w(2\pi/3)+4w(\pi/6)
 =\tfrac{20}3G+\tfrac{11}3v_3>9.8 .
\]

\textit{Coning from a rim vertex.}
Orient a competing cycle of this type so that $V\ge0$ and suppose
$V\ge9.8$. For each apex $T_j$ the disk has eleven triangles.
Two nonpositive summands would give the upper bound $9v_3$.
If one summand is nonpositive, the exceptional triangle must
contain $D$, the interior vertex of degree four, by Lemma~\ref{bad}
and $6v_3+4G<9.8$. It can contain no other interior vertex, since
the alternative bound $7v_3+3w(\pi/6)$ is also below $9.8$.
The only neighbours of $D$ on the boundary of this disk are
$B_{j-1},B_j$. Thus the exceptional triangle must be $DB_{j-1}B_j$.

Suppose this occurs for every $T_j$. Coning from $D$ then gives
four nonpositive summands, one for each $T_jB_{j-1}B_j$. Indeed,
the two conings give the same oriented tetrahedron, since the
interchange of apices compensates for the opposite orientations of
the common edge. The twelve terms at $D$ would therefore give at
most $8v_3$. Thus for some $T_j$ all the summands are positive.
The diameter maximum principle at this apex and the first assertion
of Lemma~\ref{support} give $V\le V_{17}$. The equality argument
in that lemma proves uniqueness.

\textit{The other triangulations.}
Removing a vertex of degree three changes the volume by at most
$v_3$. The nine-vertex maximum is at most $3v_3+6G$, since the
prism can be divided into three tetrahedra. Coning from a vertex
of degree at least seven gives at most $9v_3$. Both upper bounds
are less than $9.8$, so we may assume that all degrees lie between
four and six.

The triangulation is prime. Indeed, by Section~4 a separating
triangle would divide the remaining vertices into sets of three
and four. The two disks have twelve and fifteen edges, respectively,
including the boundary. At most three and five, respectively, join
interior vertices, since a planar $K_4$ on the four interior vertices
would enclose a vertex of degree three in a triangle. Hence at least
six edges on one side and seven on the other meet the boundary from
the interior. The three boundary vertices would have degree sum
at least $6+6+7>18$.

If $\Delta=5$, the degree sequence is $4^2 5^8$. Coning from a
vertex of degree four leaves a disk with chordless quadrilateral
boundary, five interior vertices and twenty edges. At most eight
edges join the boundary to the interior, so the interior graph has
at least eight edges. Since a prime triangulated sphere with more
than four vertices contains no $K_4$, the interior graph must be
$K_5$ with two disjoint edges deleted, a wheel with a square rim.
The four triangles through its centre are faces, so the centre has
degree four. Every rim vertex therefore has two boundary neighbours,
and each boundary vertex has two rim neighbours.

Label each boundary edge by the rim vertex of its incident triangle.
At every boundary vertex the label changes along a rim edge, as
one sees from the link. Each rim edge occurs once in this way, since
its other incident face contains the centre of the wheel. Thus the
two squares bound an antiprism, and the graph is $J_{17}$.

Finally, suppose $\Delta=6$ and cone from a vertex of degree six.
If $V\ge9.8$, all ten summands are positive. The chordless hexagon
bounds a disk with three interior vertices. If one has degree four,
the four incident triangles contribute at most $4G$, whence
$V\le4G+6v_3<9.8$. If $e$ edges join interior vertices, the degree
sum of these vertices is $12+e$, since the disk has eighteen edges.
Thus in the remaining case $e=3$ and all three degrees are five.
The interior triangle is a face. Of the ten triangles, six have
one interior vertex, three have two and one has three.

Let $a$ be the mean of the six angles at the interior vertices in
the first group, and $x$ the mean of the three angles at the boundary
vertices in the second group. Summing the angles at the interior
vertices gives $6a+3(\pi-x)+\pi\ge6\pi$, so $a\ge\pi/3+x/2$.
Concavity of $w$ and its monotonicity beyond $\pi/3$ give
\[
 V\le6w(\pi/3+x/2)+3w(x)+v_3 .
\]
For $x\ge\pi/3$ this is at most $6G+4v_3$. For $x\le\pi/3$ we use
the estimate
\[
 w(t)\le v_3-\tfrac13(t-\pi/3)^2,\qquad 0\le t\le\pi/2.
\]
To the left of $\pi/3$ the estimate follows from $-w''\ge\sqrt3/2$.
To the right, convexity of $-w''$ gives the tangent bound
$-w''(s)\ge1/2+(\pi/2-s)/2$. Integrating twice from $\pi/3$
gives a coefficient of at least $1/4+\pi/36>1/3$ in the quadratic
lower bound for the deficit.
Since $6(x/2)^2+3(x-\pi/3)^2\ge\pi^2/9$, we obtain
\[
 V\le 10v_3-\pi^2/27 <9.8
\]
by $v_3<1.01628$ and $\pi>3.14$. Thus only the capped square
antiprism can give equality, and again no flat diagonal can occur.
\end{proof}

\section{The maxima for eleven and twelve vertices}\label{sec:ext}

In Lemma~\ref{support} the supporting planes of $g$ were determined
by the angles of a given realization. Here we first choose the planes
by assigning weights to the vertices of the disk. This gives a bound
for each graph without first realizing it. For each of the two
extremal graphs the weights can be chosen so that equality holds.

\subsection*{A weighted bound}
Choose the orientation so that $V\ge0$ and cone from a vertex of
degree $d$. As in Section~\ref{sec:cone}, the disk has $d$ vertices
on its rim, $k=n-d-1$ interior vertices and $m=2n-4-d$ triangles.
For a triangle contributing a positive term, denote its angles by
$X$ and write $g(X)=\sum_i\Lambda(X_i)$.

Assign a positive weight to each vertex. Suppose that on each
triangle under consideration the weights $w_i$ satisfy the strict
triangle inequalities. In the Euclidean triangle with these side
lengths, let $A_i$ be the angle opposite the side of length $w_i$.
Put
\[
 H(w_1,w_2,w_3)=g(A)+\sum_i A_i\log w_i .
\]
By the sine rule the partial derivatives of $g$ at $A$ differ from
$-\log w_i$ by a common constant. Strict concavity therefore gives
\begin{equation}\label{eq:auxtri}
 g(X)\le H(w_1,w_2,w_3)-\sum_i X_i\log w_i,
\end{equation}
with equality if and only if $X=A$. Suppose that every term is
positive. The angles about each interior vertex sum to at least
$2\pi$, since the successive rays to its neighbours return to the
initial direction after positive turns of less than $\pi$.
If the rim vertices have weight one and the interior vertices have
weights at least one, summing \eqref{eq:auxtri} gives
\begin{equation}\label{eq:auxsum}
 V\le \sum_{\text{triangles}}H-2\pi\sum_{\text{interior }i}\log w_i .
\end{equation}
A triangulation of a convex polygon with the prescribed angles
attains \eqref{eq:auxsum}. Conversely, at equality each triangle has
its prescribed angles. Once a directed edge is fixed, positive
orientation determines the adjacent triangles and hence, by
connectedness of the dual graph, the entire disk up to similarity.

Put $t=7/5$ and $P=2\pi\log t$. Let $h_j$ denote the value of $H$
when $j$ of the sides have length $t$ and the others have length one.
To six decimal places,
\[
 h_0=v_3\simeq1.014942,\quad h_1\simeq1.444596,\quad h_2\simeq1.776590,\quad h_3\simeq2.072000 .
\]

\subsection*{Prime spheres and the inner graph}
A triangulated sphere is \emph{prime} if every three-cycle bounds a
face. A prime sphere on more than four vertices has minimum degree
four, and the link of any vertex is chordless. Indeed, the link of
a vertex of degree three would be a separating triangle, as would a
chord of a link together with the two edges to its apex.

Suppose that the sphere is prime and $d\ge4$. Each rim edge belongs
to a disk triangle whose third vertex is interior. These $d$
triangles are distinct. If $c$ triangles have three interior vertices,
the remaining $m-d-c$ have two. Counting incidences gives the sum
$S$ of the degrees in the sphere of the interior vertices. Giving
all interior vertices weight $t$ gives the upper bound $U$ in
\eqref{eq:auxsum}. Thus
\begin{equation}\label{eq:auxdeg}
 S=2m-d+c,\qquad U=d h_1+(m-d-c)h_2+c h_3-kP.
\end{equation}
The interior vertices induce a connected plane graph. In fact,
the interior neighbours of each rim vertex form a path, and the
paths for consecutive rim vertices meet at the third vertex of the
triangle on their common edge. Every component of the induced graph
meets one of these paths. Since the rim lies in the unbounded face,
all bounded faces are triangles. By Euler's formula the inner graph
has $e=k+c-1$ edges, and its outer facial walk has length
$\ell=2e-3c=2k-2-c$.

If $k\ge4$, then $\ell\ge4$. For a tree the length is at least six,
whereas a triangular outer cycle would separate an interior vertex
from the apex. If $\ell=4$, the walk is a simple quadrangle.
Indeed, a bridge would contribute two traversals in addition to at
least three edges of a cycle. No vertex off the outer walk can be
adjacent to the rim.

\subsection*{Separating triangles and high degrees}
Cutting along a separating triangle and capping the two components
gives spheres of orders $a,b$ with $a+b=n+3$, $a,b\ge4$. The caps
occur with opposite orientations, so $|V|\le |V_a|+|V_b|$.
For this estimate we need bounds valid for all ideal cycles,
including those with folds or coincident vertices. Coning from a
vertex of maximum degree and using $\Delta\ge\lceil 6-12/n\rceil$
gives the bounds $1,2,4,5,7,9$ times $v_3$ for orders $4,\ldots,9$,
respectively.

At order ten we shall use the bound $10v_3$. For a separating
triangle it follows from the preceding estimates for the pairs
$(4,9),(5,8),(6,7)$. It also follows by counting terms if the apex
has degree at least six, or if it has degree five and some term is
nonpositive. In the remaining prime case $d=5$, $k=4$, $m=11$ and
$c\le2$. Since $h_3>h_2$, we obtain
$U\le5h_1+4h_2+2h_3-4P<10.02<10v_3$.

For eleven vertices the pairs $(4,10),(5,9),(6,8),(7,7)$ give
at most $11v_3<11.4$. For twelve vertices we use the eleven-vertex
bound proved below. The pairs $(4,11),(5,10),(6,9),(7,8)$ then give
at most $13v_3<13.51$.
The same bounds hold if a vertex has degree at least seven or if
coning from a vertex of degree six gives a nonpositive term.
It remains to consider prime spheres of maximum degree five or six.
In the latter case we may assume that all terms in the coning from
a vertex of degree six are positive.

\subsection*{Eleven vertices}
\begin{proof}[Proof of the volume assertion of Theorem~\ref{thm:eleven}]
The degree sum is $54$. If $\Delta=5$, ten vertices have degree
five and one has degree four. Taking the latter as apex gives
$k=6$, $m=14$, $S=30$, $c=6$ and $\ell=4$. Each of the two vertices
off the quadrangle must be adjacent to all five other interior
vertices. The nine edges incident to these two vertices and the
four sides of the quadrangle would give more than $e=11$ edges.

\textit{The annulus between the two cycles.}
Take an apex of degree $d=6$. Since $k=4$ and $m=12$, the inequality
$\ell\ge4$ gives $c\le2$. If $c\le1$, \eqref{eq:auxdeg} gives
$U<11.17$. If $c=2$, the inner graph is a quadrangle with a diagonal,
and $S=20$. The common weight $t$ gives $U\simeq11.46147$, slightly
above the volume in Theorem~\ref{thm:eleven}. Suppose an interior
vertex has degree four. Change its weight to $s=8/5$, leaving the
other three interior weights at $t$. Put
\[
 D_1=H(s,1,1)-h_1,\quad D_2=H(s,t,1)-h_2,\quad D_3=H(s,t,t)-h_3.
\]
Each of the two sides of the quadrangle incident to this vertex
bounds a triangle with two interior vertices. Thus the numbers of
incident triangles with one, two and three interior vertices are
$(1,2,1)$ if the vertex lies off the diagonal and $(0,2,2)$ if it
is an endpoint. By \eqref{eq:auxsum}, $V$ is at most
\[
 6h_1+4h_2+2h_3-4P-2\pi\log(s/t)
 +\max\{D_1+2D_2+D_3,2D_2+2D_3\}<11.36 .
\]
We are left with four interior vertices of degree five. Denote the
endpoints of the diagonal by $A$ and the other vertices by $B$,
using the same letter for both vertices of each kind. A vertex of
type $A$ has two rim neighbours, one of type $B$ three. The
triangles about each vertex form a fan on consecutive rim edges.
Thus the four rim arcs have lengths $1,2,1,2$ in cyclic order,
with consecutive arcs meeting at the vertex opposite their common
quadrangle side. These arcs determine the annulus uniquely. The
degrees of the apex, the four interior vertices, the four arc
endpoints and the two remaining rim vertices are $6,5^4,5^4,4^2$,
respectively. To identify the graph, contract an edge from the
north pole of an icosahedron to a vertex of its upper pentagonal
ring. The vertices nonadjacent to the contracted vertex are the
south pole and three consecutive vertices of the lower ring. All
four have degree five and induce precisely the quadrangle with a
diagonal just described.

\textit{Realization of the graph.}
Give the vertices of types $A$ and $B$ weights $a$ and $b$,
respectively, and each rim vertex weight one. Let $T(x,y,z)$ be the
angle opposite the side of length $x$ in a triangle with sides
$x,y,z$. The excesses of the angle sums over $2\pi$ are
\begin{align*}
 F_A(a,b)&=T(a,1,1)+2T(a,b,1)+2T(a,b,a)-2\pi,\\
 F_B(a,b)&=2T(b,1,1)+2T(b,a,1)+T(b,a,a)-2\pi.
\end{align*}
Let $a\in[1.4323560844,1.4323560846]$ and
$b\in[1.3648438620,1.3648438623]$, and denote the endpoints by
subscripts $-$ and $+$. Both functions are negative at the lower
left corner of this rectangle and positive at the upper right
corner, as verified at the end of the section. By the cosine rule,
$\cos T(x,y,1)=(y^2+1-x^2)/(2y)$. Its derivative with respect to
$y$ is $(x^2+y^2-1)/(2y^2)$, positive for the pairs occurring here.
Thus $T(x,y,1)$ increases with $x$ and decreases with $y$.
Moreover, $T(a,b,a)=\arccos(b/(2a))$ and
$T(b,a,a)=\pi-2T(a,b,a)$. Hence $F_A$ increases with $a$ and
decreases with $b$, whereas $F_B$ increases with $b$ and decreases
with $a$. Consequently
$F_A(a_-,b)<0<F_A(a_+,b)$ for all $b$ in the interval. The unique
zero $a(b)$ of $F_A(\cdot,b)$ depends continuously on $b$ by strict
monotonicity and compactness. Similarly $F_B(a,b_-)<0<F_B(a,b_+)$
for all $a$ in the interval. The intermediate value theorem now
gives a zero of $F_B(a(b),b)$.

Assign length $1/(w_iw_j)$ to the edge $ij$. Multiplying the three
lengths in triangle $ijk$ by $w_iw_jw_k$ gives the prescribed
opposite sides. Since the angles about each interior vertex sum to
$2\pi$, the holonomy about that vertex is trivial. Such loops
generate the fundamental group of the disk punctured at the
interior vertices, so the triangles develop consistently in the
plane.

Each rim angle is the sum of at most three angles less than
$47^\circ$. The angle sums give a total boundary turn of $2\pi$.
To see that the developed boundary is strictly convex, fix a directed
side. As the edge directions turn once, the displacements normal to
that side are first nonnegative and then nonpositive. Thus the line
of each side supports the polygon. The boundary has winding number
one in the interior and zero outside. Every interior preimage has
local degree one, and local openness precludes an interior point
mapping to the boundary. Hence the development is injective.

Only angles opposite rim edges can reach $85^\circ$. The disk is
therefore strictly Delaunay, and the lifting argument of Section~2
gives the prescribed faces of the ideal hull after adjoining
infinity. Since $a,b$ exceed one, the realization attains
\eqref{eq:auxsum}. Its volume $V_{11}>11.4$ exceeds all the bounds
for the other graphs. Uniqueness follows from the equality
criterion in \eqref{eq:auxsum}.
\end{proof}

\subsection*{Twelve vertices}
\begin{proof}[Proof of Theorem~\ref{thm:twelve}]
For a prime sphere of maximum degree six, take a vertex of degree
six as apex. Then $k=5$, $m=14$ and $c\le4$, so \eqref{eq:auxdeg} gives
\[
 V\le 6h_1+4h_2+4h_3-5P<13.492.
\]
If $\Delta=5$, every vertex has degree five. Now $k=6$, $m=15$,
$S=30$, $c=5$ and $\ell=5$. Some interior vertex lies off the
outer walk. Its five neighbours all belong to the inner graph, so
the five edges at this vertex and its five-cycle link account for
all $e=10$ edges. The inner graph is therefore a wheel with
pentagonal boundary. Each vertex of the pentagonal ring has two
consecutive rim neighbours. This determines the annulus and gives
the icosahedral graph.

Choose a symmetric decoration of the regular ideal icosahedron.
By edge transitivity we can rescale all horospheres by the same
factor so that they are tangent along every edge. We claim that in
the disk the weights are $1$ on the rim, $u=2\sin54^\circ$ on the
ring and $2u\sin36^\circ$ at the centre. Both interior weights
exceed one. By the sine rule the auxiliary triangles occur in three
sets of five, with angle triples, from the rim inwards,
\[
 (108,36,36),\qquad (72,72,36),\qquad (54,54,72)
 \quad\text{in degrees}.
\]
The angle sums at a ring vertex and at the centre are, respectively,
$108+2(72)+2(54)=360$ and $5(72)=360$. Each rim angle is $108^\circ$,
and the opposite angles at every internal edge sum to less than
$180^\circ$.

To verify the claim, normalize the decoration of the regular hull
to height one at infinity. The projected lengths are $1/(w_iw_j)$,
where the weights are the inverse square roots of the finite
diameters. By rotation symmetry the ring vertices have a common
weight. The five congruent isosceles triangles at the centre have
the last angle triple above. For ring weight $r$ the rim equation is
$2T(1,r,1)+T(1,r,r)=108^\circ$. The left side decreases strictly
with $r$ and takes the required value at $u$. This determines the
remaining angles. The regular ideal icosahedron thus attains
\eqref{eq:auxsum} and is the unique maximizer among disks with
positive terms. Its volume is
\[
 V_{\rm ico}=5\Lambda(2\pi/5)+25\Lambda(\pi/5)>13.51 .
\]
Here we used $\Lambda(\pi-x)=-\Lambda(x)$ and the duplication
identity $2\Lambda(3\pi/10)=2\Lambda(\pi/5)-\Lambda(2\pi/5)$.
See also \cite[Table~1]{G}.

\textit{One nonpositive term.}
Two nonpositive terms give at most $13v_3$. Suppose that exactly
one triangle $E$ contributes a nonpositive term. Call an interior
vertex \emph{low} if the angles at that vertex in the positive
triangles sum to less than $2\pi$. Only vertices of $E$ can be low.
Every vertex of $E$ belongs to a positive disk triangle and is
therefore finite. Each edge of $E$ incident to an interior vertex
also belongs to a positive triangle, so its endpoints are distinct.

At a low vertex let $\beta\in[0,\pi]$ be the unsigned angle of $E$.
The corresponding turn is $-\beta$ modulo $2\pi$, even in the
collinear case. The four positive turns thus sum to $\beta$ modulo
$2\pi$. Since their sum lies in $(0,2\pi)$, it equals $\beta$. If
the two rim vertices of $E$ coincide, the angle at the sole interior
vertex is zero, so that vertex cannot be low.

Suppose first that at least two vertices are low. The three images
of the vertices of $E$ are then distinct and their corner angles
sum to $\pi$, even in the collinear case. At one of the low vertices
the four positive angles have sum at most $\pi/2$, hence mean at most
$\pi/8$. The function $w$ of Section~\ref{ten} is concave and is
increasing up to $\pi/3$. Jensen's inequality therefore gives
$V\le10v_3+4w(\pi/8)<13.20$.

\textit{At most one low vertex.}
Give the low vertex weight one. If none is low, choose any interior
vertex of $E$ and give it weight one. Give the other five interior
vertices weight $t$ and all rim vertices weight one. Sum
\eqref{eq:auxtri} over the fourteen positive triangles, subtracting
$5P$ for the five angle sums of at least $2\pi$. Before the change of
weight, the sum of $H$ over the full disk was $5(h_1+h_2+h_3)$.

At a ring vertex the numbers of incident triangles with one, two
and three interior vertices are $(1,2,2)$. Changing its weight
replaces $h_j$ by $h_{j-1}$ in each of these five terms. The term
to be omitted for $E$ is at least $h_0$ since $h_0<h_1<h_2<h_3$.
Changing the weight at the centre replaces five terms $h_3$ by
$h_2$, of which one corresponds to $E$. Thus
\[
 V\le\max\{6h_1+5h_2+3h_3,\ 5h_1+9h_2\}-5P<13.20.
\]
This proves the assertion for all ideal cycles. The volume of the
regular icosahedron rounds to $13.529628$, the value given in
\cite[Table~1]{R25}. All its dihedral angles are $3\pi/5$, which
corrects the comparison with the regular solid in
\cite[Remark~1]{R25}.
\end{proof}

\subsection*{Verification of the inequalities}\label{sec:certificate}
The numerical inequalities in this section are verified by
\texttt{verify\_extension.py} using interval arithmetic with integer
endpoints and outward rounding. The program uses Machin's identity
for $\pi$, Taylor bounds for cosine, bisection with certified
endpoint signs for angles, and the series for
$\operatorname{arctanh}$ for logarithms. Integrating the logarithm of Euler's
sine product term by term gives
\[
 \Lambda(x)=x\left(1-\log(2x)+\sum_{j=1}^{40}
 \frac{\zeta(2j)(x/\pi)^{2j}}{j(2j+1)}+R\right),\qquad
 0\le R\le\frac{2(2/5)^{41}}{1-2/5}
\]
for $0<(x/\pi)^2\le2/5$. For $\zeta(2)$ and $\zeta(4)$ the program
uses the exact values. For the remaining even arguments it bounds
the tail of the sum by an integral. At the lower left and upper
right corners of the parameter rectangle, respectively,
$10^{10}(F_A,F_B)$ lies in $(-.70,-.68)\times(-6.23,-6.21)$ and
$(.78,.80)\times(6.01,6.03)$. The resulting volume bounds are
\begin{align*}
 11.4492897426&< V_{11}<11.4492897983,\\
 13.5296281984&< V_{12}<13.5296281985.
\end{align*}

\section{The twenty-seven dihedral angles at eleven vertices}\label{sec:arith}

\begin{proof}[Proof of the angle assertion of Theorem~\ref{thm:eleven}]
We determine the field generated by the coordinates of the
eleven-vertex maximizer. A single reduction modulo $173$ will show
that if any one of its dihedral angles were a rational multiple of
$\pi$, a field of degree $28$ would contain a primitive $43$rd root
of unity.

\textit{Coordinates.}
Retain the weights $a,b$ of Section~\ref{sec:ext} and put $z=1/a^2$.
Place the endpoints of the diagonal at $(\pm z/2,0)$ and one of the
other two vertices of the quadrangle at $(0,h)$, $h>0$. The two
reflections of the weighted disk preserve edge lengths. Since one
triangle determines the development, these symmetries act by
reflections in the coordinate axes. The two rim neighbours of the
right endpoint are therefore $(x,\pm1/2)$, and the intermediate
vertex of the upper rim arc is $(0,r)$ with $r=h+1/b$.

\begin{figure}[htbp]
\centering
\includegraphics[width=.41\linewidth]{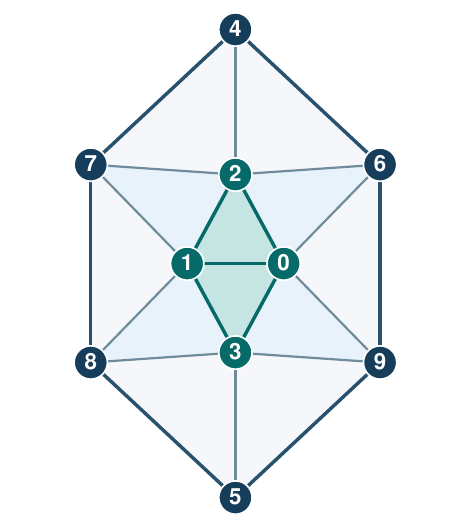}
\caption{The disk obtained by taking vertex 10 of the eleven-vertex
maximizer to infinity. The diagonal joins 0 to 1. The rim vertices
in cyclic order are $6,4,7,8,5,9$. Each rim edge and the vertex at
infinity span a face.}
\label{fig:eleven}
\end{figure}

The edge lengths of Section~\ref{sec:ext} give
\[
 h^2=\frac{z}{b^2}-\frac{z^2}4,\quad (2x-z)^2=4z-1,\quad
 x^2+(h-1/2)^2=b^{-2},\quad x^2+(r-1/2)^2=1 .
\]
Subtracting the last two equations and substituting back, we obtain
\[
 2h=1+b-2/b,\qquad 4x^2=4-b^2,\qquad
 4zx=5-b^2+z^2-4z .
\]
In the order indicated in Figure~\ref{fig:eleven}, the finite
vertices $u_0,\ldots,u_9$ have complex coordinates
\[
 \frac z2,\ -\frac z2,\ ih,\ -ih,\ ir,\ -ir,\
 x+\frac i2,\ -x+\frac i2,\ -x-\frac i2,\ x-\frac i2 .
\]
Their real and imaginary parts generate $K=\mathbb Q(b,z)$.
Indeed, $z$ is the length of the horizontal diagonal and
$b=1/(r-h)$. Conversely, the formulas above express $x,h,r$ in
terms of $b,z$.

\textit{Degree of the coordinate field.}
Eliminating $x$ and $h$ gives $P(b,z)=Q(b,z)=0$, where
\begin{align*}
 P(b,z)&=(5-b^2+z^2-4z)^2-4z^2(4-b^2),\\
 Q(b,z)&=(b+b^2-2)^2-4z+b^2z^2.
\end{align*}
The resultants of $P$ and $Q$ with respect to $z$ and $b$ are
$256f(b)$ and $256g(z)$, respectively, with
\begin{align*}
 f(T)={}&T^{14}+4T^{13}-5T^{12}-34T^{11}+T^{10}+112T^9+24T^8-192T^7\\
         &-18T^6+208T^5-40T^4-148T^3+48T^2+40T-12,\\
 g(T)={}&T^{14}-18T^{13}+118T^{12}-420T^{11}+1250T^{10}-2842T^9+5219T^8\\
        &-7724T^7+9139T^6-8422T^5+5358T^4-2044T^3+406T^2-34T+1.
\end{align*}
For each $d\in\{f,g\}$, calculation in $\mathbb F_{41}[T]$ gives
\[
 T^{41^{14}}\equiv T\pmod d,\qquad \gcd(d,T^{41^j}-T)=1\quad (j=2,7).
\]
The degree of any irreducible factor must divide 14 but can divide
neither 2 nor 7. Thus both polynomials are irreducible modulo 41
and, being monic, are irreducible over $\mathbb Q$.

The remainder on dividing $b^6P$ by $Q$ as polynomials in $z$ is
$16(A(b)z+B(b))$, where
\begin{align*}
 A(T)&=T^8+T^7-4T^6-3T^5+6T^4+2T^3-10T^2+4,\\
 B(T)&=-T^8-2T^7+5T^6+9T^5-10T^4-12T^3+12T^2+4T-4.
\end{align*}
Since $f$ is the minimal polynomial of $b$ and $\deg A<14$,
$A(b)\ne0$. Thus $z=-B(b)/A(b)$. The fields generated by $b$ and
$z$ have the same degree, and both are real. It follows that
\[
 K=\mathbb Q(b)=\mathbb Q(z),\qquad [K:\mathbb Q]=14,\qquad [K(i):\mathbb Q]=28.
\]

The program \texttt{exact\_angles.py} checks each resultant by
evaluating the Sylvester determinant at 33 distinct arguments.
Indeed, each matrix has order at most eight and its entries have
degree at most four, so each determinant has degree at most 32.
The program also verifies the remainder and the two irreducibility
tests.

\textit{Reduction of the edge cross ratios.}
For an edge $jk$, let $c,d$ be the opposite vertices in the two
incident faces. Put
\[
 R=\frac{(u_c-u_j)(u_d-u_k)}{(u_c-u_k)(u_d-u_j)},\qquad
 W=R/\overline{R}\in K(i).
\]
We use the limiting value when one of the vertices is $u_{10}=\infty$.
Under a M\"obius transformation taking the endpoints to zero and
infinity, the two faces lie in vertical planes. A horizontal
section of the dihedral wedge consists locally of a sector whose
rays point towards the images of $u_c,u_d$. Their ratio is $R$,
so $W=e^{\pm 2i\delta}$ for the interior dihedral angle $\delta$.
Reversing the order of either pair of vertices inverts $W$.

The substitutions $b\mapsto110$ and $i\mapsto80$ define a
homomorphism from $\mathbb Z[b,i]$ to $\mathbb F_{173}$. Indeed,
$f$ is monic and minimal, $K$ is real, and $f(110)=0$, $80^2=-1$
in the residue field. We extend the homomorphism by inverting only
elements with nonzero images. Since $A(110)=119$, the coordinate
formulas give
\[
 (z,h,x,r)\longmapsto(146,153,69,142).
\]
The reductions of the finite coordinates and their complex
conjugates are
\[
\begin{array}{c|rrrrrrrrrr}
 j&0&1&2&3&4&5&6&7&8&9\\ \hline
 u_j&73&100&130&43&115&58&109&144&64&29\\
 \overline{u_j}&73&100&43&130&58&115&29&64&144&109
\end{array}
\]
The entries in each row are distinct. Hence all the cross ratios
and their inverses are defined after reduction. Ordering each pair
of opposite vertices by increasing label, we obtain the following
values of $W^4$ in the residue field.
\[
\begin{array}{rc|rc|rc}
 (j,k) & W^4 &(j,k) & W^4 &(j,k)& W^4\\ \hline
 (0,1)&57&(2,4)&124&(5,8)&60\\
 (0,2)&84&(2,6)&95&(5,9)&124\\
 (0,3)&138&(2,7)&51&(5,10)&124\\
 (0,6)&148&(3,5)&124&(6,9)&136\\
 (0,9)&83&(3,8)&95&(6,10)&132\\
 (1,2)&138&(3,9)&51&(7,8)&14\\
 (1,3)&84&(4,6)&60&(7,10)&135\\
 (1,7)&83&(4,7)&124&(8,10)&132\\
 (1,8)&148&(4,10)&124&(9,10)&135\\
\end{array}
\]
None of these values is one. Since the multiplicative group of the
residue field has order $172=4\cdot43$, the order of each reduced
$W$ is divisible by 43. If $\delta/\pi$ were rational, then $W$
would have finite order in $K(i)$. Every relation $W^m=1$ persists
under reduction, so this order would also be divisible by 43.
A power of $W$ would then be a primitive $43$rd root of unity in
$K(i)$, which is impossible since its degree $42$ does not divide
$28$.
\end{proof}

\textit{An independent check on the denominators.}
If $\delta/\pi=p/q$ in lowest terms, then $W$ has order $q$, so
$\varphi(q)$ divides $28$. Four distinct prime divisors of $q$
would give $\varphi(q)\ge1\cdot2\cdot4\cdot6=48$. With at most
three prime divisors we have
\[
 \frac{q}{\varphi(q)}
 =\prod_{\ell\mid q,\ \ell\ {\rm prime}}\frac{\ell}{\ell-1}
 \le 2\cdot\frac32\cdot\frac54=\frac{15}{4},\qquad q\le105.
\]
The angle intervals computed by \texttt{verify\_extension.py}
exclude every denominator in this range. For example, the edge
from 4 to infinity in Figure~\ref{fig:eleven} has angle $2T(1,b,1)$
between $93.93361^\circ$ and $93.93362^\circ$. The volume
$11.449290$ in \cite[Table~1]{R25} agrees with our value to six
decimal places, but neither of the listed denominators 7 and 14
is possible.

\section{The Volume max conjecture through ten vertices}\label{sec:nets}
A prime $6$-net is a simplicial sphere of maximum degree at most six
in which every three-cycle bounds a face \cite{DE}. The convex
ideal equilateral realization of \cite[Proposition~3]{DE} admits the
decoration of Lemma~\ref{support}. Indeed, decorate each ideal face
with its unique triple of mutually tangent horocycles. By symmetry
the point of tangency on each side is the foot of the perpendicular
from the opposite vertex. The equilateral condition identifies these
points in adjacent faces. Since an ideal centre and a point on a
horosphere determine the horosphere, the two faces induce the same
horospheres at the endpoints of their common edge. Going around each
vertex gives a consistent decoration.

\begin{cor}\label{prime}
The Volume max conjecture of \cite[\S4]{DE} holds for all prime
$6$-nets on at most ten vertices, with uniqueness up to isometry
and orientation.
\end{cor}
\begin{proof}
Apart from the tetrahedron, a prime net has minimum degree at least
four. This excludes five vertices by the degree sum. The link of a
vertex of maximum degree is chordless. At least one vertex other
than the apex must lie off the link, since a polygon with at least
four sides cannot be triangulated without a diagonal. For six and
seven vertices Euler's formula gives $\Delta\ge4$ and $\Delta\ge5$,
respectively. In either case exactly one vertex lies inside the
disk, so the net is a bipyramid. The same holds for eight vertices
if $\Delta=6$. For $\Delta=5$ the eight-vertex net is the one in
Theorem~\ref{eightthm}, by the classification in Section~4.

For the volume maximum among convex ideal bipyramids see Adams
\cite[Theorem~2.1]{AdamsBP}. To compare with all ideal cycles for
$l=4,5,6$, place the poles at $0,\infty$ and the equatorial vertices
at the $l$th roots of unity. Take the horosphere at infinity to have
height $H=2\sin(\pi/l)$, those at the equatorial vertices to have
diameter $H$, and that at zero to have diameter $1/H\le H$. These
horospheres are tangent along every edge. Coning the $l$ radial
triangles from infinity gives $l$ terms of volume $w(2\pi/l)$, with
$w$ as in Section~\ref{ten}. By concavity and the values $w(\pi/2)=G$,
$w(\pi/3)=v_3$, the total volume is at least $lG>(l-1)v_3$.
Lemma~\ref{support} gives the assertion for bipyramids. For the
regular tetrahedron it follows directly from strict concavity.

\textit{Nine vertices.}
If $\Delta=5$, Section~5 gives a single graph and
Theorem~\ref{ninethm} applies. Suppose $\Delta=6$. In the convex
equilateral realization of \cite[Proposition~3]{DE}, take a vertex
of degree six to infinity. As in the pentagonal disk of Section~4,
the chordless hexagonal link encloses two interior vertices, each
incident to a run of boundary edges. The minimum degree restricts
the run lengths to $2,4$ or $3,3$.

By tangency, the consecutive boundary vertices of the run at $X$
lie on the circle of radius $\sqrt{H d_X}$ about $X$, with successive
chords of length $H$. If two successive vertices were collinear
with $X$, their chord would be a diameter. Every chord of the run
would then be a diameter, whereas the run contains at least three
distinct vertices. The two transition triangles share the edge
joining the circle centres, which are distinct by tangency. The
two transition vertices belong to both circles. Neither lies on
the line of centres, since a point of intersection on that line
would be the only common point. Thus all eight disk triangles are
nondegenerate, and convexity makes the eight cone terms positive.
The diameter bound of Lemma~\ref{support} follows from the maximum
principle after that lemma, since all degrees are at most six.

To obtain a lower bound for the reference volume, assign to each
disk triangle the angles of a right isosceles triangle. In each of
the six triangles on a boundary edge place the right angle at the
interior vertex. For runs of lengths $2,4$ place both transition
right angles at the vertex of the shorter run. For lengths $3,3$
place one at each interior vertex. Each interior vertex receives
four right angles and hence has total angle at least $2\pi$.
Lemma~\ref{support} gives $V_{\rm ref}\ge8G>7v_3$ and the desired
uniqueness.

\textit{Ten vertices.}
By Section~\ref{ten} it remains to consider $\Delta=6$. Again take
an apex of degree six in the convex equilateral realization of
\cite[Proposition~3]{DE}. In the hexagonal disk the three interior
vertices induce a path or a triangle. Indeed, six triangles contain
boundary edges and each of the other four contains at least one
edge joining two interior vertices. If there are $e$ such edges and
$t$ triangles with three interior vertices, counting incidences
gives $2e=4+2t$.

For an interior vertex $X$ of degree $\delta_X$, let $b_X$ count
the triangles at $X$ containing a boundary edge. In the path case
each interior edge belongs to two transition triangles, so
$b_X=\delta_X-2$ at a leaf and $b_X=\delta_X-4$ at the middle
vertex. In the triangle case each interior edge belongs to one
transition triangle and the central triangle, so $b_X=\delta_X-3$.

\textit{Positivity of the cone terms.}
Send the apex to infinity and normalize $H=1$. Let $P$ be the
Euclidean convex hull of the finite vertices. If some cone term
vanishes, the corresponding disk triangle lies in a vertical
supporting plane. The facet in that plane contains infinity.
Since the triangles of the facet are connected across edges, some
triangle $\infty AB$ shares its edge $AB$ with a disk triangle
$ABX$ in the facet. These triangles lie on opposite sides of the
geodesic $AB$ in the facet. Thus $X$ lies strictly between $A$ and
$B$ on the supporting line of $P$. The edge $AB$ belongs to the
hexagonal link, so chordlessness makes $X$ an interior vertex of
the disk. Tangency gives
\[
 d_A=d_B=1,\qquad |A-B|=1,\qquad
 |A-X|=|B-X|=\sqrt{d_X}.
\]
It follows that $X$ is the midpoint of $AB$ and $d_X=1/4$.

Every link edge that forms a disk triangle with $X$ must be a
diameter of the circle of radius $1/2$ about $X$. A supporting
line through an interior point of the segment $AB$ contains the
whole segment. Thus the only such diameter is $AB$, and $b_X=1$.
It follows that $b_Y\ge1$ for every interior vertex $Y$. Indeed,
in the triangle case every degree is at least four. In the path
case both leaves have at least two boundary edges in their runs,
so $X$ must be the middle vertex. Since a circle through the
endpoints of a unit segment has radius at least $1/2$, tangency now
gives $d_Y\ge1/4$ for every finite vertex.

For any triangle $XYZ$ at $X$, possibly collinear, put
$x=\sqrt{d_Y/d_X}$ and $y=\sqrt{d_Z/d_X}$. By the cosine rule,
\[
 2\cos\angle YXZ=x/y+y/x-xy\le x+y-xy\le1
 \quad (x,y\ge1),
\]
with equality only for $x=y=1$. Each angle at $X$ is therefore at
least $\pi/3$, and the inequality is strict if one neighbour is $A$
or $B$.

If the open segment $AX$ contained a further vertex, the geodesic
$AX$ would cut off a subpolygon of the vertical facet. Its triangle
on $AX$ would have third vertex in that segment and hence planar
angle zero at $X$. The same argument applies to $XB$. Thus $ABX$
is the only vertical triangle at $X$. The lower faces project to a
tiling of $P$, so the remaining triangles at $X$ cover a half-disk
locally. There are at least three of them, and their angles at $X$
sum to $\pi$. This contradicts the strict inequality at the edges
$XA$ and $XB$. All reference cone terms are therefore positive.
As before, the diameter maximum principle applies.

\textit{The volume comparison.}
For a formal assignment of right isosceles triangles, an interior
vertex of degree $d$ needs at least $8-d$ right angles to have total
angle at least $2\pi$. Place the right angle of each of the six
boundary triangles at its interior vertex.

In the triangle case the interior degrees sum to fifteen. For
$(5,5,5)$ orient the three interior edges cyclically and place the
right angle of each transition triangle at the head of its interior
edge. Any choice in the central triangle then suffices. For
$(4,5,6)$ place both incident transition right angles and the
central right angle at the vertex of degree four, and the remaining
transition right angle at the vertex of degree five.

In the path case the interior degrees sum to fourteen. Give each
leaf of degree four both its transition right angles and assign all
remaining right angles to the middle vertex. This suffices for
middle degree six with leaves $(4,4)$, middle degree five with
leaves $(4,5)$, and middle degree four with leaves $(5,5)$. In all
the cases just considered Lemma~\ref{support} gives
$V_{\rm ref}\ge10G>9v_3$ and uniqueness.

In the last path case let $X,Y,Z$ be the successive interior
vertices, of degrees $4,4,6$. The table gives a formal assignment
in units of $\pi/10$, with the angles at the named vertices listed
first and in the indicated order.
\begin{center}\small
\begin{tabular}{@{}lcc@{}}
\toprule
Interior corners & Count & Angles\\
\midrule
$X$ & 2 & $(6,2,2)$\\
$X,Y$ & 2 & $(4,4,2)$\\
$Y,Z$ & 2 & $(6,2,2)$\\
$Z$ & 4 & $(4,3,3)$\\
\bottomrule
\end{tabular}
\end{center}
Each interior angle sum is $20$ in these units. The duplication
formula for $\Lambda$ and Lemma~\ref{support} give
\[
 V_{\rm ref}\ge4w(3\pi/5)+2w(\pi/5)+4w(2\pi/5)=18L>8.97 .
\]
Two nonpositive terms would give at most $8v_3$. If there is
exactly one such term, either some vertex of degree four lies off
the exceptional triangle or that triangle contains both $X,Y$.
In either case Lemma~\ref{bad} gives at most
$\max\{5v_3+4G,6v_3+3w(\pi/6)\}<8.97$. Thus any competitor of
volume at least $V_{\rm ref}$ has only positive terms. The first
assertion of Lemma~\ref{support} and its equality criterion finish
the proof.
\end{proof}

\section{The smallest triangulated counterexample}\label{small}
By a \emph{marked realization} of a triangulated sphere we mean a
full-dimensional convex ideal hull with distinct labelled vertices,
together with a subdivision of its boundary into the prescribed
triangles. A diagonal in a facet has interior dihedral angle $\pi$.
We call the realization \emph{exact} if it has no such diagonal.
The distinction affects attainment of the supremum and the
interpretation of numerical searches admitting flat edges
\cite[\S1]{R94}, \cite[Remark~1]{R25}.

\begin{thm}\label{smallthm}
For every triangulated sphere with at most seven vertices the
marked volume maximum exists, is unique up to isometry for fixed
labels, and equals the supremum over exact realizations. Each
marked dihedral angle at this maximum is a rational multiple of
$\pi$. Of the nine types, five attain the supremum exactly and
four require flat diagonals. Thus the least number of vertices of
a triangulated counterexample to the Rational Angle Conjecture is
eight, both for attained exact maxima and for marked maxima.
\end{thm}

\begin{center}\small
\begin{tabular}{@{}clcc@{}}
\toprule
Vertices & Type or disk at a universal vertex & Marked maximum & Flat edges\\
\midrule
4 & Tetrahedron & $v_3$ & 0\\
5 & Triangular bipyramid & $2v_3$ & 0\\
6 & Octahedron & $4G$ & 0\\
6 & Triangulated pentagon & $3v_3$ & 1\\
7 & Pentagonal bipyramid & $5w(2\pi/5)$ & 0\\
7 & Octahedron with one tetrahedral cap & $4G+v_3$ & 0\\
7 & Hexagon, path without a common corner & $4v_3$ & 2\\
7 & Hexagon, central triangle with three ears & $4v_3$ & 3\\
7 & Hexagon, fan at one corner & $4w(\pi/4)$ & 1\\
\bottomrule
\end{tabular}
\end{center}

\begin{figure}[ht]
\centering
\includegraphics[width=.98\linewidth]{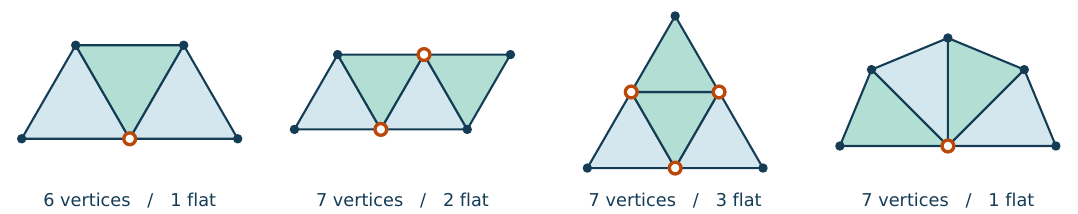}
\caption{The four marked maximizers with flat edges, with a universal
vertex at infinity. Open circles indicate vertices joined to infinity
by flat edges. The first three disks consist of equilateral triangles.
The last disk is a fan of four isosceles triangles with vertex angle
$\pi/4$ at the common vertex.}
\label{flatdisks}
\end{figure}

\begin{proof}
\textit{The nine triangulations.}
A vertex is \emph{universal} if it is adjacent to every other vertex.
The complementary disk at such a vertex is a triangulated polygon
without interior vertices. If the minimum degree is at least four,
the count on the smaller side of a separating triangle in Section~4
excludes such a triangle for at most seven vertices. By
Section~\ref{sec:nets} the only possibilities are the octahedron
and the pentagonal bipyramid.

Otherwise, except for the tetrahedron, remove a vertex of degree
three and cap its link by a triangle. Reversing this operation
amounts to stacking a tetrahedron on a face. At five vertices we
obtain the triangular bipyramid. Each of its faces contains two
equatorial vertices of degree four, so stacking on any face gives
a six-vertex sphere with a universal vertex. The corresponding disk
is a triangulated pentagon. Its diagonals share a vertex, so the
sphere has two universal vertices, at least one in every face.
A further stacking therefore leaves a universal vertex. Stacking on
the octahedron gives the single capped type in the table.

Up to dihedral symmetry the triangle, quadrilateral and pentagon
each admit a unique triangulation. The dual tree of a triangulated
hexagon is either a star or a path. A star forces the central
triangle to join alternate vertices. For a path, the first three
successive triangles form a pentagonal fan. The final ear attaches
to the last triangle either along the side at the centre of the fan
or along the side opposite the centre. These are the other two
hexagonal disks in Figure~\ref{flatdisks}. The sorted numbers of
triangles at the disk vertices in the three cases are, respectively,
$(1,1,1,3,3,3)$, $(1,1,2,2,2,4)$ and $(1,1,2,2,3,3)$.
Adding two to each entry gives the degrees away from the universal
vertex, so the three spheres are distinct.

\textit{Disks at a universal vertex.}
Place the universal vertex at infinity and let $P$ be the planar
convex hull of the finite vertices. Since the ideal hull is
full-dimensional, $P$ has positive area. Every marked edge from
infinity lies in a vertical supporting plane, so its finite endpoint
lies on $\partial P$. In a vertical facet each finite vertex is
joined to infinity, forcing a fan in the order along that side.
Thus the link traces the boundary of $P$, including its straight
angles. A straight angle occurs precisely when the corresponding
edge to infinity subdivides a vertical facet.

In upper half-space coordinates the lift $(z,t)\mapsto(z,|z|^2+t^2)$
takes geodesic hemispheres to planes and preserves vertical
supporting planes. Over the interior of $P$ the hull lies above a
piecewise affine lower surface. The triangles of this surface
project to a tiling of $P$. None is degenerate, since the vertical
facets consist entirely of the fans described above.
A marked diagonal in a lower facet gives equality in the local
Delaunay test. For the converse constructions we shall have strict
inequalities. By Section~2 these make the interpolant of $|z|^2$
convex with a strict bend across every internal edge. The lower
triangles and the fans then give the prescribed marked hull.
The dihedral angles along finite edges are the opposite-angle sums
of Section~2.

Let $q_i$ be the number of triangles incident to a polygon vertex
$i$. If $\max q_i\le3$, we attain the upper bound $(n-3)v_3$ by
taking all triangles equilateral. To construct the development,
start with a directed edge and attach the triangles in the order
of a rooted dual tree. Across each diagonal the two subpolygons
share only the endpoints of the diagonal. Each attachment thus
adds one new vertex, determined by the two angles at the common
edge and the choice of the opposite side.

At every stage the partial disk is convex. Indeed the angles at
the endpoints of the common edge do not exceed their final values,
which are at most $\pi$. Before attachment both are strictly less
than $\pi$, so the common edge is an entire exposed side. The two
convex pieces have disjoint interiors and their union has a simple
boundary without reflex angles. The development is unique up to
similarity and reflection. The sums of opposite angles are
$2\pi/3$ on the internal edges. Since equality in the volume
bound requires every tetrahedron to be regular, the resulting
marked hull is the unique maximizer. Its flat edges correspond to
the vertices with $q_i=3$.

To approximate this hull by exact realizations, consider each
triangle containing both kinds of corners. Decrease the angles at
its $q_i=3$ corners by $\varepsilon$ and distribute the removed
angle equally among its $q_i<3$ corners. Leave the other triangles
unchanged. Each vertex with $q_i=3$ has four distinct neighbours
in the disk, while at most three vertices of the disk have $q_i=3$.
Hence every straight angle decreases by at least $\varepsilon$.
For $0<\varepsilon<\pi/12$ all angles remain positive and none
increases by more than $2\varepsilon$. At a vertex with $q_i\le2$
the total angle is at most $2\pi/3+4\varepsilon<\pi$, and the same
bound holds for the sum across an internal diagonal. Developing
these triangles as above gives exact hulls converging to the marked
hull by continuity of the sine rule.

\textit{The exceptional fan.}
If $q_i=4$, all four triangles meet at one vertex. Let $a_j$ denote
their angles there, so $\sum_j a_j\le\pi$. By concavity and symmetry
each triangle contributes at most $w(a_j)$, with equality only when
its base angles are equal. Since $w'(a)=-\log(2\sin(a/2))$ and $w$
is strictly concave,
\[
 \sum_{j=1}^4 w(a_j)\le 4w\left(\tfrac14\sum_j a_j\right)
 \le 4w(\pi/4).
\]
Equality requires $a_j=\pi/4$ for each $j$. Both base angles are
$3\pi/8$, so the sums across the internal diagonals are $3\pi/4$.
The preceding construction now gives a single straight angle.
Taking all $a_j=a$ with $a$ slightly less than $\pi/4$ gives
$4a<\pi$ and paired base-angle sums $\pi-a<\pi$. This yields the
required exact approximations. All the dihedral angles of the
maximizing disks are rational multiples of $\pi$.

\textit{The remaining types.}
For the two bipyramids without a universal vertex,
Section~\ref{sec:nets} gives uniqueness even among ideal cycles.
The radial triangles have vertex angle $2\pi/l$ and base angles
$\pi/2-\pi/l$, so all dihedral angles are rational multiples of
$\pi$.

For the capped octahedron, split the oriented chain along the
triangle of attachment, adding that triangle with opposite
orientations to the two pieces. The bounds for signed volumes give
$V\le4G+v_3$ for any shape of the section. Gluing the regular
octahedron and the regular tetrahedron on opposite sides of an
ideal triangle attains this bound. The three dihedral angles along
the common triangle are $\pi/2+\pi/3<\pi$. At each of its edges
the two pieces lie in the wedge bounded by the two exterior faces
at that edge. Consequently a segment joining the pieces crosses
the common plane in the three half-planes that bound the triangle,
and hence in the triangle itself. This proves convexity. Equality
requires each piece to maximize with positive orientation. The
gluing is then determined since a labelled ideal triangle has no
moduli. All the dihedral angles are rational multiples of $\pi$.

The five types without flat edges in the table attain their maxima
in exact realizations. For each of the other four, the approximations
prove equality of the supremum with the marked maximum, and uniqueness
precludes attainment by an exact realization. The maximizer of
Theorem~\ref{eightthm} is strictly simplicial and also maximizes among
marked competitors. This proves minimality in both senses.
\end{proof}

The restriction to triangulations is essential. If the quadrilateral
faces of the six-vertex triangular prism are prescribed, its volume
maximizer already has a dihedral angle $\arccos(3/4)$
\cite[Example~1.7]{G}. Triangulating those faces allows bending
along the new diagonals and thus changes the class of competitors.

\subsection*{Computational materials}
The ancillary files contain the interval computations of
Section~\ref{sec:ext} and the finite field calculations of
Section~\ref{sec:arith}. They also give the denominator check for
eight vertices and checks for the smaller triangulations. An
independent numerical reconstruction gives the faces and the
angle multiplicities of the eleven-vertex polyhedron. The accompanying
instructions specify the inputs and expected outputs.

\bigskip
\noindent\textbf{Declaration of generative AI use.} During this work, the authors used OpenAI's ChatGPT and Anthropic's Claude as research assistants to explore candidate proof strategies, check intermediate derivations, generate scripts for numerical verification, summarize background literature, and improve the clarity, structure, and language of the manuscript. The authors checked the proofs and derivations, verified the cited sources, reviewed and tested all code, revised the manuscript in full, and take full responsibility for the content of the paper.

\end{document}